\documentclass[11pt]{article}
\usepackage[utf8]{inputenc}
\usepackage{amsmath, amsthm, amssymb, parskip}
\usepackage[dvipsnames]{xcolor}
\usepackage{enumerate, comment}

\usepackage{todonotes}
\usepackage{multicol}
\usepackage{tikz}
\usetikzlibrary{decorations.markings, calc}
\usepackage{graphicx}
\usepackage{mathtools,mdframed}
\usepackage{adjustbox}
\usepackage{booktabs}
\usepackage[left=1in,right=1in,top=1in,bottom=1in,bindingoffset=0cm]{geometry}

\usepackage{hyperref}
\hypersetup{colorlinks=true,linkcolor=red,anchorcolor=blue,citecolor=green,filecolor=blue,urlcolor=blue,bookmarksnumbered=true,pdfview=FitB}

\usepackage{pop-ups/wildramsey-popups}

\usepackage[capitalise]{cleveref}
\DeclareDocumentCommand{\T}{O{n}O{r}}{\Ts_{#2}(#1)}
\newtheorem{theorem}{Theorem}[section]
\newtheorem{problem}{Problem}[section]
\newtheorem{lemma}[theorem]{Lemma}
\newtheorem{corollary}[theorem]{Corollary}

\newtheorem{conjecture}[theorem]{Conjecture}

\DeclareMathOperator{\Ts}{T}

\DeclareMathOperator{\RT}{\bf{RT}}

\theoremstyle{definition}

\newtheorem{claim}{Claim}
\newenvironment{proofc}{\begin{proof}[Proof of Claim]}{\end{proof}}

\definecolor{green}{RGB}{50,205,50}

\title{Wild-matching Ramsey numbers}

\author{Nicholas Crawford \footnote{Los Medanos College, \texttt{ ncrawford@losmedanos.edu}.}
\and
Aleyah Dawkins \footnote{Carnegie Mellon University, \texttt{adawkins@andrew.cmu.edu}.}
\and
Emily Heath \footnote{California State Polytechnic University Pomona, \texttt{eheath@cpp.edu}.}
\and Owen Henderschedt \footnote{Iowa State University, \texttt{owenhen@iastate.edu}.}
\and Coy Schwieder \footnote{\texttt{coyschwieder@icloud.com}.}}

\date{}

\begin{document}

\maketitle

\begin{abstract}
    The wild-matching Ramsey number is a variant of the classical Ramsey number in which a maximum matching of the host complete graph is colored ``wild'' and may be used as any color to complete a monochromatic subgraph. That is, $r_{M}(G_1,G_2,\ldots,G_k)$ is the smallest integer $n$ such that in any $k$-coloring of the edges of $K_n$ with a wild maximum matching, there is some $i\in[k]$ for which there exists a copy of $G_i$ with each edge colored either wild or color $i$. Initially studied by Lesgourgues, Liebenau, and Taylor, we determine several families of graphs for which allowing a wild maximum matching decreases the Ramsey number. We conjecture that, for most connected graphs, the wild-matching Ramsey number shares the same asymptotic growth rate as the classical problem, and we prove this conjecture for all graphs exhibiting polynomial Ramsey growth. Furthermore, we determine exact values and tight bounds for the wild-matching Ramsey numbers of several specific graph families, including several families for which the classical number remains unknown. 
\end{abstract}

\section{Introduction}

 Given graphs $G$ and $H$, the Ramsey number of $G$ and $H$, denoted $r(G,H)$, is the smallest integer $n$ such that every red-blue edge-coloring of $K_n$ contains either a red copy of $G$ or a blue copy of $H$. When $G$ and $H$ are complete graphs, say $G=K_s$ and $H=K_t$, we write $r(s,t)$. Ramsey's celebrated theorem from 1930 \cite{Ramsey1930} showed that such an $n$ always exists, and determining exact Ramsey numbers has become a central problem of extremal combinatorics. See \cite{RamseyDynamicSurvey} for a dynamic survey of Ramsey numbers.
 
In 2022, D. Angell \cite{Angell} proposed the following related problem in an issue of Parabola, a magazine of mathematical puzzles.

\begin{problem}[\cite{Angell}]\label{prob:Angell}
 Consider $K_8$ with vertices $\{1,2,\dots 8\}$ such that the edges $12, 34, 56$, and $78$ are joined by two parallel edges, one red and one blue. Show that in any edge-coloring of the remaining (simple edges) of $K_8$, with red and blue, there exists either a red $K_3$ or a blue $K_4$.
\end{problem}

Motivated by this question, Lesgourgues, Liebenau, and Taylor \cite{LLT25} coined the term \textit{purple edges} to describe edges that are allowed to contribute to either red or blue monochromatic substructures, rather than referring to parallel edges. Lesgourgues et al. investigated the implications of including purple edges in much greater detail, which we will describe shortly. First, however, we explicitly formulate Angell's problem as a Ramsey-type variant, while also allowing a multicolor version. 

The multicolor Ramsey numbers are among the most well-studied generalizations of classical Ramsey numbers. Given graphs $G_1,\dots,G_k$, the Ramsey number $r(G_1,\dots,G_k)$ is the smallest integer $n$ such that every edge-coloring of $K_n$ with colors $[k]$ contains a copy of $G_i$ whose edges all have color $i$, for some $i\in [k]$. When all $G_i$ are the same graph $G$, we write $r(G;k)$.

To indicate that an edge can contribute to monochromatic substructures of any color, we use the term \textit{wild}, inspired by the analogous role of a wild card in card games.

We define the \textit{wild-matching Ramsey number} $r_{M}(G_1,G_2,\ldots,G_k)$ to be the smallest integer $n$ such that in any $k$-coloring of the edges of $K_n$ with a maximum matching $M$ colored wild, there is some $i\in[k]$ such that there exists a copy of $G_i$ in which each edge is wild or color $i$. When $G_i$ is a clique on $x_i$ vertices for each $i$, we use the notation $r_M(x_1,x_2,\ldots,x_k)$. When all $G_i$ are the same graph $G$, we use the notation $r_M(G;k)$ or $r_M(x;k)$ if $G=K_x$.

Using this notation, Angell's problem can be rephrased as the statement that $\Compare{angell}{r_M(3,4)\leq 8}$. Clearly, $r_M(G_1,\dots,G_k)\leq r(G_1,\dots,G_k)$, and since $r(3,4)=9$, this example demonstrates that the presence of a wild, or purple, matching in \cref{prob:Angell} can in fact decrease the classical Ramsey number. This phenomenon, however, does not always occur. Using computational methods, McKay and Radziszowski \cite{MR95}, later verified formally by Gauthier and Brown \cite{GB24}, showed that $r(4,5)=25$. Lesgourgues et al. \cite{LLT25}  then found an edge-coloring of $K_{24}$ in which a maximum matching is colored wild, the remaining edges are colored red and blue, and there is no $K_4$ whose edges are all red or wild and no $K_5$ whose edges are all blue or wild. This shows that $\Compare{five-lower}{r_M(4,5)>24}$, and hence, together with $\Compare{five-upper}{r_M(4,5)\leq r(4,5)=25}$, implies $\Compare{five}{r_M(4,5)=r(4,5)=25}$. Lesgourgues et al. asked whether $r_M(3,t)<r(3,t)$ for all $t\geq 3$, and more generally, the question of when $r_M(G_1,\dots,G_k)<r(G_1,\dots,G_k)$ holds is at the heart of our paper.

One focus of the work of Lesgourgues et al. was to understand the effect of adding wild edges, not necessarily according to a prescribed structure such as a matching, but rather according to their number. Given integers $s,t\geq 2$ and $n<r(s,t)$, they defined $g(n;s,t)$ to be the largest integer $g$ such that there exists an edge-coloring of $K_n$ with colors red, blue, and wild, with exactly $g$ wild edges, containing no $K_s$ whose edges are all red or wild and no $K_t$ whose edges are all blue or wild. Among other results, they related $g(n;s,t)$ to \textit{Ramsey-Tur\'an numbers}. For integers $n,s,t$, let $\RT_s(n,t)$ denote the maximum number of edges in an $n$-vertex $K_s$-free graph $G$ with independence number $\alpha(G)<t$. 

\begin{theorem}[\cite{LLT25}]
For any integer $s \geq 3$, and for any $c > 0$ small enough, we have \[g(n;s,cn) = (1-o(1))\RT_s(n,cn).\]
\end{theorem}

They further explored bounds on $g(n;3,t)$ in terms of $\RT_3(n,t)$ for broader ranges of $t$ and provided exact values of $g(n;s,t)$ for small values of $n,s,t$ by employing computational methods. 

Shifting focus to the structure of the wild edges, they defined $g_M(n;s,t)$ as the largest integer $m$ such that there exists a matching $M$ of size $m$ in $K_n$ and an edge-coloring in which $M$ is colored wild, the rest of the edges are colored red and blue, and there exists no $K_s$ colored with red and wild and no $K_t$ colored with blue and wild. Since a maximum matching in $K_n$ has size $\lfloor n/2\rfloor$, we have
\[
r_M(s,t)>n
\quad\Longleftrightarrow\quad
g_M(n;s,t)=\left\lfloor \frac n2\right\rfloor.
\]

Equivalently,
\[
r_M(s,t)=1+\max\left\{n<r(s,t):
g_M(n;s,t)=\left\lfloor\frac{n}{2}\right\rfloor
\right\}.
\]

Lesgourgues et al. determined exact values for $g_M(n;s,t)$ for small values of $n,s,t$.

The focus of this paper is to understand how allowing a wild maximum matching can change the multicolor Ramsey number. In Section \ref{sec:difference}, we conjecture that for most connected graphs, the wild-matching Ramsey number shares the same asymptotic growth rate as the classical problem, and we prove this conjecture for all graphs exhibiting polynomial Ramsey growth. 

The rest of the paper is devoted to studying  wild-matching Ramsey numbers for various graph families. Many of our results concern pairs of cliques, stars, paths, cycles, and wheels; however, we also prove several multicolor results. In each case, the corresponding classical Ramsey number is either well-studied or known exactly.

In Section \ref{sec:cliques}, we determine $r_M(4,4)$ and $r_M(3,3,3)$, proving that the construction giving the lower bound in the latter result is unique.

In Section \ref{sec:cycles}, we study cycles. First, we give a lower bound on $r_M(C_s,C_t)$ for all $t\geq s\geq 3$ and provide exact values in the case $s\in\{3,4\}$. This demonstrates that the wild-matching Ramsey number is not monotonically increasing, as $\Compare{intro-three}{r_M(C_3,C_3)=5}$ while $\Compare{intro-short}{r_M(C_3,C_t)=t}$ for $t \geq 4$. Next, we prove upper and lower bounds on $r_M(C_4;k)$. Coincidentally, we can add a wild matching to the constructions of standard Ramsey numbers and still not generate a monochromatic $C_4$. This provides us with our quadratic lower bound. The upper bound uses techniques from linear algebra and gives an exact linear coefficient, which is still unknown in the classical setting. 

In Section \ref{sec:stars}, we determine the exact multicolor wild-matching Ramsey number for stars.

Finally, in Section \ref{sec:immune}, we provide a lower bound for the wild-matching Ramsey number of $C_3$ versus matching immune graphs, that is, graphs with no matching cut. We provide the sharpness example of $C_3$ versus the $n$-vertex wheel $W_n$. 

To avoid repeatedly saying that a copy of $G_i$ uses only edges of color $i$ and wild edges, we will say that $G_i$ is colored $i$, with the convention that wild edges are also allowed. 

\textbf{AI Statement:} AI was used in helping the authors in the organization and proofreading of the paper. All proofs were original ideas of the authors and the manuscript was written by the authors. 

\emph{In PDF readers that support layers, select a \textcolor{PUink}{purple formula} to compare wild and classical Ramsey results and select $\times$ to close the card.}

\section{Can the wild maximum matching change the Ramsey number?}\label{sec:difference}

The motivating question is:
\begin{quote}
Can a wild maximum matching change the asymptotic growth rate of the multicolor Ramsey number?
\end{quote}

There are some small cases showing this behavior is possible. Consider $P_3$ and $P_4$. On one hand $r(P_3;k)= k+O(1)$ and $r(P_4;k) = 2k+O(1)$, however on the other hand, it is easy to see that \[\CompareDisplay{paththree}{r_M(P_3;k) = 3} \qquad \text{and} \qquad \CompareDisplay{pathfour}{r_M(P_4;k)=4}.\] One might wonder whether there are other graphs $G$ for which a wild maximum matching collapses the multicolored Ramsey number to a constant. This however can not happen.

\begin{lemma}\label{lem:general-multicolor-linear}
   Let $G$ be a connected graph which is not a subgraph of $P_4$. Then for any $k\geq 4$, \[r_M(G;k) > 2 \left \lfloor \frac{k}{4} \right \rfloor.\] 
\end{lemma}

\begin{figure}[h!]
    \centering
    \resizebox{0.99\textwidth}{!}{\input{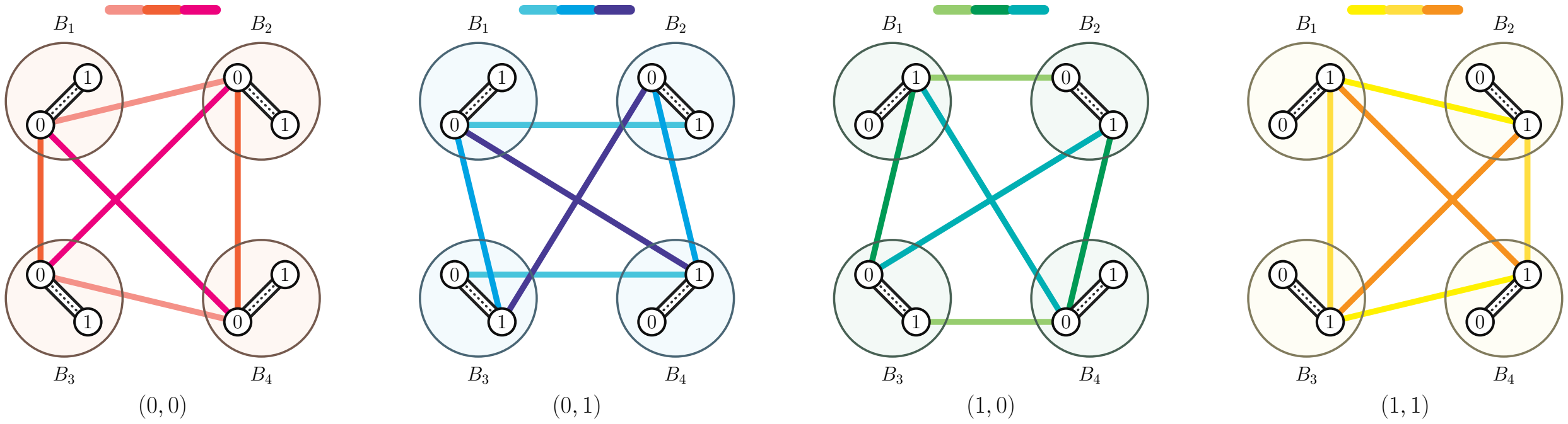}}
    \caption{An illustration of \cref{lem:general-multicolor-linear}. Wild edges are indicated as dotted within each $B_i$.}
    \label{fig:gen-multicolor-linear}
\end{figure}

\begin{proof}
Let $n = \lfloor k/4\rfloor $. We present a edge-coloring of $K_{2n}-M$ where $M$ is a wild maximum matching which contains no monochromatic copy of $G$. See Figure \ref{fig:gen-multicolor-linear} for a small example.  

For each $i\in[n]$, let
\[B_i=\{v_i^0,v_i^1\}, \quad V(K_{2n})=\bigcup_{i=1}^n B_i, \quad \text{and} \quad M=\{v_i^0v_i^1:i\in[n]\}.\] Thus $M$ is a perfect matching of $K_{2n}$, whose edges we color wild.

Let \[\varphi:\binom{\{B_1,\dots,B_n\}}{2}\longrightarrow[n]\] be a proper edge-coloring of the complete graph on $\{B_1,\dots,B_n\}$. Such a coloring exists since $\chi'(K_n)\leq n$ for every $n\geq 1$. For each $(a,b)\in\{0,1\}^2$, let $\mathcal{C}_{ab}=\{(a,b,c):c\in[n]\}$, so that the four color palettes $\mathcal{C}_{00}, \mathcal{C}_{01}, \mathcal{C}_{10}, \mathcal{C}_{11}$ are pairwise disjoint. Define a copy

\[\varphi_{ab}:\binom{\{B_1,\dots,B_n\}}{2}\longrightarrow\mathcal C_{ab}\]
of $\varphi$ by \[\varphi_{ab}(B_iB_j)=(a,b,\varphi(B_iB_j)).\]

We now color every edge of $K_{2n}\setminus M$ as follows. For
$i<j$ and $a,b\in\{0,1\}$, set \[\Phi(v_i^av_j^b)=\varphi_{ab}(B_iB_j).\]

The construction uses at most $4n \leq k$ colors so what remains to verify is that such a coloring contains no monochromatic copy of $G$. Indeed, consider any color $i$. 
Write $i=(a,b,c)$. Since $\varphi$ is a proper edge-coloring, the edges colored $c$ form a matching in $K_n$ and each such edge gives rise to exactly one edge colored $i$ in $K_{2n}$. Hence, each $B_j$ is incident to at most one edge colored $i$.
Thus, every component of the subgraph of $K_{2n}$ induced by edges colored $i$ or wild, is either a $K_1, K_2$, or $P_4$. Since $G$ is connected and $G \not \subseteq P_4$, such coloring contains no monochromatic $G$ as desired.
\end{proof}

The lower bound in \cref{lem:general-multicolor-linear} is deliberately crude, and simply illustrates a linear lower bound for such wild-matching Ramsey numbers. This rules out the possibility, for all but the exceptional cases, of a collapse in the multicolored Ramsey number to a constant with the introduction of a wild maximum matching. This does however give rise to another question: Is this asymptotic collapse phenomenon possible with functions of higher growth rate? We conjecture the answer is no.

\begin{conjecture}[Wild Matching Stability Conjecture]\label{conj:stability} Let $G$ be a fixed connected graph with at least one edge and $G\notin\{P_2,P_3,P_4\}$. Then \[
r_M(G;k)=r(G;k)^{1+o(1)}.
\]
\end{conjecture}

For polynomial growth in the multicolored Ramsey number, the above conjecture implies \[r(G;k) = k^{\alpha +o(1)} \implies r_M(G;k) = k^{\alpha + o(1)}.\]

Let $f:[m]\to \{0,1\}$. Given $\{x,y\}\in \binom{[m]}{2}$ with $x<y$ and $(a,b)\in \{0,1\}^2$, we say $f$ \textit{covers} $(\{x,y\},(a,b))$ if $f(x) = a$ and $f(y)= b$. We say a collection of functions $f_1,\dots, f_{L}:[m]\to\{0,1\}$ is a \textit{2-universal family of size $L$}, if for any $\{x,y\}\in \binom{[m]}{2}$ with $x<y$, and $(a,b)\in \{0,1\}^2$, there exists some $\ell\in [L]$ such that $f_\ell$ covers $(\{x,y\},(a,b))$.

\begin{lemma}\label{lem:universal-2-family}
For any $m\geq 2$, there exists a $2$-universal family of size at most $\lceil 8 \log_2m \rceil$. 
\end{lemma}

\begin{proof}
Fix $m\geq 2$ and let $L=\lceil 8\log_2 m\rceil$. Uniformly and independently at random choose functions $f_1,\dots, f_L : [m]\to \{0,1\}$. For any $\{x,y\}\in \binom{[m]}{2}$ with $x<y$ and $(a,b)\in \{0,1\}^2$, the probability that no $f_{\ell}$ covers $(\{x,y\},(a,b))$ is \[\left(\frac{3}{4}\right)^L.\] Thus, the expected number of pairs $(\{x,y\},(a,b))$ that are not covered by any of the $f_\ell$ is at most \[4\binom{m}{2} \left(\frac{3}{4}\right)^L < 1.\] Thus, there exists some choice of $f_1,\dots, f_L$ which covers all pairs and hence is a $2$-universal family. 
\end{proof}

\begin{lemma}\label{lem:double-lift-construction}
Let $G\neq K_2$ be a connected graph, and let $H$ be obtained from $G$ by deleting one leaf adjacent to each vertex which has at least one leaf-neighbor. Then for every $k\geq 1$ and $2 \le m<r(H;k)$,
\[r_M(G;kL)>2m,\]
where
\[L=\left\lceil 8\log_2 m\right\rceil.\]
\end{lemma}

\begin{proof}
Let $G$ be a graph and let $H$ be as defined in the statement. Fix $k\geq 1$ and $2 \le m < r(H;k)$. Define $L = \lceil 8 \log_2 m \rceil$. 

Let $\psi:\binom{[m]}{2}\to [k]$ be a coloring of the edges of $K_m$ with $k$ colors that contains no monochromatic copy of $H$. To show $r_M(G;kL)>2m$, we present a coloring $\varphi$ of the edges of $K_{2m}-M$ with color set $[k]\times [L]$, where $M$ is a maximum matching colored wild, and no graph consisting of the edges of any fixed color together with the wild edges contains a copy of $G$. 

For each $x\in V(K_m) = [m]$, we create two vertices $x^0$ and $x^1$ and define \[M = \{x^0x^1 : x\in [m]\}.\] Next we take a 2-universal family $f_1,\dots,f_L$, which exists by \cref{lem:universal-2-family}, and for every $\{x,y\}\in \binom{[m]}{2}$ with $x<y$, and every $(a,b)\in \{0,1\}^2$, choose some $\ell\in [L]$ such that $f_\ell$ covers $(\{x,y\}, (a,b))$, and define \[\varphi(x^ay^b) = (\psi(xy), \ell).\]

Clearly $\varphi$ colors the non-wild edges of $K_{2m}$ using at most $kL$ colors. Now suppose for contradiction that there is some fixed color, say $(c,\ell)$, such that the graph consisting of the edges colored $(c,\ell)$ together with the wild edges, contains a copy of $G$. Let \[T_{\ell} = \{x^a\in V(K_{2m}):f_{\ell}(x) = a\}.\] 

Note that for every $x\in [m]$, exactly one of $x^0$ or $x^1$ is in $T_{\ell}$, namely $x^a$ where $f_{\ell}(x)=a$. Also, the endpoints of every edge colored $(c,\ell)$ must be in $T_{\ell}$. Thus, every vertex $x^{1-a}\notin T_{\ell}$ is a leaf in the graph consisting of the edges colored $(c,\ell)$ together with the wild edges, since it is incident only to the wild edge $x^ax^{1-a}\in M$. Therefore, every vertex of the copy of $G$ which lies outside $T_{\ell}$ must correspond to a leaf of $G$. Moreover, for every vertex of $G$ which is adjacent to at least one leaf, at most one of its leaf-neighbors can lie outside $T_{\ell}$, since its image is incident to only one wild edge. For each such vertex, delete the leaf-neighbor which lies outside $T_{\ell}$ if one exists, and otherwise delete any one of its leaf-neighbors. The remaining graph is isomorphic to $H$ and is contained entirely in $T_{\ell}$. Since $T_{\ell}$ contains exactly one endpoint of every edge in $M$, this copy of $H$ contains no wild edges. Therefore projecting $x^{f_{\ell}(x)}$ to $x$ for every vertex of this copy of $H$ gives a copy of $H$ in $K_m$ all of whose edges are colored $c$, contradicting that $\psi$ contains no monochromatic copy of $H$.
\end{proof}

We now prove the special case of \cref{conj:stability} for polynomial growth.

\begin{theorem}\label{thm:wild-matching-stability-poly} If $G$ is a connected graph which is not a subgraph of $P_4$, and there exists a positive real number $\alpha$ such that \[r(G;k) = k^{\alpha+o(1)},\] then \[r_M(G;k) = k^{\alpha+o(1)}.\] \end{theorem}

\begin{proof}[Proof of \cref{thm:wild-matching-stability-poly}]

Clearly $r_M(G;k)\leq r(G;k)=k^{\alpha+o(1)}$, so it suffices to show that for any $\varepsilon>0$, for all sufficiently large $k$,
\[
r_M(G;k)\geq k^{\alpha-\varepsilon}.
\]

Fix $0 < \varepsilon < \alpha$ and let
\[k_0=\left\lfloor \frac{k}{10(\alpha+1)\log_2k}\right\rfloor.\]

\textbf{Case 1: $\delta(G)\geq 2$.}
Set $m=r(G;k_0)-1$ and $L=\left\lceil 8\log_2m\right\rceil$.

Since $r(G;k_0)=k_0^{\alpha+o(1)}$, for all sufficiently large $k$, $m<k_0^{\alpha+1}$. Thus
\[L\leq 8(\alpha+1)\log_2k_0+1 \leq 9(\alpha+1)\log_2k.\]
Therefore, by the definition of $k_0$,
\[k_0L \leq \frac{k}{10(\alpha+1)\log_2k} \cdot 9(\alpha+1)\log_2k<k. \]

Since $\delta(G)\geq 2$, the graph $H$ in \cref{lem:double-lift-construction} is simply $G$. Thus
\[r_M(G;k) \geq r_M(G;k_0L) > 2m = 2r(G;k_0)-2.\]

Since $r(G;k_0)=k_0^{\alpha+o(1)}$,
for all sufficiently large $k$, $r(G;k_0)\geq k_0^{\alpha-\varepsilon/2}.$ Hence $r_M(G;k)\geq k_0^{\alpha-\varepsilon/2}$.

Also, since every positive power of $k$ eventually grows faster than $\log k$, for all sufficiently large $k$,
\[k_0\geq k^{1-\frac{\varepsilon}{2(\alpha+1)}}.\]
Therefore \[r_M(G;k) \geq k^{\left(1-\frac{\varepsilon}{2(\alpha+1)}\right) \left(\alpha-\frac{\varepsilon}{2}\right)} \geq k^{\alpha-\varepsilon}.\]
Thus the desired lower bound holds when $\delta(G)\geq 2$.

\textbf{Case 2: $\delta(G)=1$.}
For every vertex in $G$ adjacent to a leaf, delete exactly one of its leaf-neighbors and call the resulting graph $H$.

\begin{claim}
We have $r(H;k)=k^{\alpha+o(1)}$.
\end{claim}

\begin{proofc}
Since $H\subseteq G$, we have $r(H;k)\leq r(G;k)=k^{\alpha+o(1)}$. It remains to prove the corresponding lower bound.

If $G$ is a tree, then since $G$ is not a subgraph of $P_4$, both $G$ and $H$ have at least two edges. Thus both have multicolor Ramsey number $\Theta(k)$ \cite{eg75}. Hence $r(G;k)=k^{1+o(1)}$ and $r(H;k)=k^{1+o(1)}$, so $\alpha=1$ and the claim follows.

Now suppose $G$ contains a cycle. Then $H$ also contains a cycle. Let $F$ be any $G$-free graph. Create $F'$ by repeatedly deleting a vertex whose current degree is at most $|V(G)|-1$.

We first claim that $F'$ is $H$-free. Suppose instead that $F'$ contains a copy of $H$. Every vertex from which a leaf was deleted when defining $H$ has degree at least $|V(G)|$ in $F'$. We can therefore greedily choose a new neighbor for each such vertex to replace the deleted leaf. At each step fewer than $|V(G)|$ vertices are unavailable, so an unused neighbor always exists. This produces a copy of $G$ in $F'\subseteq F$, a contradiction.

Now consider the edges removed during the deletion process. When a vertex is deleted, it has at most $|V(G)|-1$ neighbors remaining. Color these edges with distinct colors from $1,\dots,|V(G)|-1$. Each color class is a forest. Indeed, if one color class contained a cycle, then the first vertex of that cycle to be deleted would have both of its cycle-neighbors still present, so its two incident cycle-edges would have received different colors, a contradiction.

Since $H$ contains a cycle, each of these forests is $H$-free. Together with $F'$, this partitions $E(F)$ into at most $|V(G)|$ $H$-free graphs. Therefore
\[r(G;k)\leq r(H;|V(G)|k).\]
Replacing $k$ by $\left\lfloor k/|V(G)|\right\rfloor$ gives
\[r(H;k)\geq r\left(G;\left\lfloor\frac{k}{|V(G)|}\right\rfloor\right)=k^{\alpha+o(1)}.\]
Thus $r(H;k)=k^{\alpha+o(1)}$.
\end{proofc}

Now set $m=r(H;k_0)-1$ and $L=\left\lceil 8\log_2m\right\rceil$. By the claim, $r(H;k_0)=k_0^{\alpha+o(1)}$, so for all sufficiently large $k$, $m<k_0^{\alpha+1}$. Thus
\[L\leq 8(\alpha+1)\log_2k_0+1\leq 9(\alpha+1)\log_2k.\]
Therefore, by the definition of $k_0$,
\[k_0L\leq \frac{k}{10(\alpha+1)\log_2k}\cdot 9(\alpha+1)\log_2k<k.\]

By \cref{lem:double-lift-construction},
\[r_M(G;k)\geq r_M(G;k_0L)>2m=2r(H;k_0)-2.\]

Since $r(H;k_0)=k_0^{\alpha+o(1)}$, for all sufficiently large $k$, $r(H;k_0)\geq k_0^{\alpha-\varepsilon/2}$. Hence $r_M(G;k)\geq k_0^{\alpha-\varepsilon/2}$.

As in Case 1, for all sufficiently large $k$,
\[k_0\geq k^{1-\frac{\varepsilon}{2(\alpha+1)}}.\]
Therefore
\[r_M(G;k)\geq k^{\left(1-\frac{\varepsilon}{2(\alpha+1)}\right)\left(\alpha-\frac{\varepsilon}{2}\right)}\geq k^{\alpha-\varepsilon}.\]
Thus the desired lower bound also holds when $\delta(G)=1$.
\end{proof}

\section{Cliques}\label{sec:cliques}
We begin by considering wild matching Ramsey numbers for cliques. The smallest cases are straightforward: $\Compare{three}{r_M(3,3)=5}$, which follows quickly from the uniqueness of the $2$-edge-coloring of $K_5$ avoiding monochromatic triangles together with a suitable coloring of $K_4$, and $\Compare{threefour}{r_M(3,4)=8}$, which follows from the standard argument for $r(3,4)=9$. We therefore focus on the first cases where the wild matching introduces additional structure, namely $r_M(4,4)$ and $r_M(3,3,3)$.

\begin{theorem}
We have $\Compare{four}{r_M(4,4)=15}$.
\end{theorem}

\begin{proof}
We first show that $r_M(4,4)>14$. To do so, we present a red-blue edge-coloring $\varphi$ of $K_{14}-M$ where $M$ is a maximum matching colored wild which contains no monochromatic $K_4$. 

Let $V(K_{14}) = \{i^0, i^1:i\in \mathbb{Z}_7\}$ and let $M = \{i^0i^1: i\in \mathbb{Z}_7\}$. We write $R$ and $B$ for the red and blue subgraphs of $K_n-M$, respectively. For any distinct pair of elements in $\mathbb{Z}_{7}$, we can write them as $i$ and $j = i+d$ where $d\in \{1,2,3\}$. We now color the edges between $\{i^0,i^1\}$ and $\{(i+d)^0,(i+d)^1\}$ as follows where rows are indexed by $i^0,i^1$ and columns by $(i+d)^0,(i+d)^1$.
\[
\begin{array}{c}
d=1\\[3pt]
\begin{pmatrix}
\textcolor{red}{R} & \textcolor{red}{R}\\
\textcolor{blue}{B} & \textcolor{blue}{B}
\end{pmatrix}
\end{array}
\qquad
\begin{array}{c}
d=2\\[3pt]
\begin{pmatrix}
\textcolor{red}{R} & \textcolor{blue}{B}\\
\textcolor{blue}{B} & \textcolor{red}{R}
\end{pmatrix}
\end{array}
\qquad
\begin{array}{c}
d=3\\[3pt]
\begin{pmatrix}
\textcolor{blue}{B} & \textcolor{red}{R}\\
\textcolor{blue}{B} & \textcolor{red}{R}
\end{pmatrix}
\end{array}
\]

We now verify that such a coloring contains no monochromatic $K_4$. Note that any $K_4$ contains either 0,1, or 2 wild edges. If a $K_4$ contains $2$ wild edges, then by the above matrices, there are two blue and two red edges in the induced $K_4$ and it is not monochromatic.

Next suppose a $K_4$ contains 1 wild edge. By symmetry we may assume this edge is $0^00^1$. Then $N_R(0^0)\cap N_R(0^1) = \{3^1,6^0\}$ and $N_B(0^0)\cap N_B(0^1) = \{3^0, 6^1\}$. Since $3^16^0$ is colored blue and $3^06^1$ is colored red, such a $K_4$ is not monochromatic.

Finally suppose a $K_4$ contains 0 wild edges and suppose for contradiction it is monochromatic. Up to symmetry we can assume that either $0^0$ or $0^1$ is in the $K_4$. If $0^0$ is in the $K_4$, and it is monochromatic red then there must be a red $K_3$ in $N_R(0^0)$ which is a contradiction as \[N_R(0^0)= \{1^0, 1^1, 2^0, 3^1, 5^0, 6^0\}\] and the red edges induced by this set form a 6-cycle $1^02^03^11^15^06^01^0$.

If the $K_4$ is monochromatic blue, then there must be a blue $K_3$ in $N_B(0^0)$ which is a contradiction as \[N_B(0^0) = \{2^1, 3^0, 4^0, 4^1, 5^1, 6^1\}\] and then blue edges induced by this set are $\{2^13^0, 2^14^0, 3^05^1, 4^06^1, 4^15^1, 5^16^1\}$ which is triangle-free.

Similarly if $0^1$ is in the $K_4$ and it is monochromatic red, then there must be a red $K_3$ in $N_R(0^1)$ which is a contradiction as \[N_R(0^1)= \{2^1, 3^1, 4^0, 4^1, 5^1, 6^0\}\] and the red edges induced by this set are $\{2^14^1, 2^15^1,  2^16^0, 3^15^1, 4^05^1, 4^06^0\}$ which is triangle free.

Finally, if $0^1$ is in the $K_4$ and its monochromatic blue, then there must be a blue triangle in $N_B(0^1)$ which is a contradiction as \[N_B(0^1)=\{1^0, 1^1, 2^0, 3^0, 5^0, 6^1\}\] and the blue edges induced by this set are $\{1^05^0, 1^06^1, 1^12^0, 1^13^0, 2^05^0, 2^06^1\}$ which again is triangle-free.

Thus, our coloring contains no monochromatic $K_4$ and $r_M(4,4)>14$.

We now show that $r_M(4,4)\leq 15$. According to McKay's database of Ramsey graphs~\cite{mckay_ramsey_data} (see also~\cite{MR95}), among all Ramsey $(4,4)$-graphs on $15$ vertices—that is, graphs on $15$ vertices containing neither a clique of size $4$ nor an independent set of size $4$—every such graph has at least $50$ edges. This implies if a red-blue coloring of $K_{15}-M$ with wild maximum matching $M$ containing no monochromatic $K_4$ exists, then number of red edges $e(R)\geq 50$ and likewise the number of blue edges $e(B)\geq 50$. Together with $M$, this implies that $e(K_{15})\geq 50+50+7 \geq 107$ which is a contradiction as $e(K_{15})=\binom{15}{2}=105$. Thus, $r_M(4,4)\leq 15$ and together with the construction gives $r_M(4,4)=15$ as desired.
\end{proof}

\begin{theorem}\label{thm:K3K3K3}
We have $\Compare{triangle}{r_M(3,3,3)=15}$. Moreover, up to isomorphism and permutation of the colors, the only $3$-edge-coloring of $K_{14}-M$, where $M$ is a perfect matching colored wild, that avoids monochromatic triangles is one in which each color class together with $M$ is isomorphic to $C_{14}(1,4,7)$.
\end{theorem}

\begin{proof}
We first prove the upper bound $r_M(3,3,3)\leq 15$. Suppose for contradiction that $\varphi$ is a $3$-edge-coloring of $K_{15}-M$, where $M$ is a maximum matching colored wild, such that $\varphi$ contains no monochromatic triangle. Let $uv\in M$. Since $u$ has $13$ neighbors distinct from $v$, by the pigeonhole principle there is some color, say $c$, appearing on at least five edges incident to $u$. Let $x_1,\dots,x_5$ be such that $\varphi(ux_i)=c$ for every $i\in[5]$.

Consider the subgraph induced by $\{v,x_1,\dots,x_5\}$. No edge of this subgraph can have color $c$ or be wild. Indeed, if $vx_i$ has color $c$, then $uvx_i$ is a monochromatic triangle of color $c$, since $uv$ is wild. Similarly, if $x_ix_j$ has color $c$ or is wild, then $ux_ix_j$ is a monochromatic triangle of color $c$. Thus every edge among $\{v,x_1,\dots,x_5\}$ is colored with one of the other two colors. Since $r(3,3)=6$, these six vertices contain a monochromatic triangle, again a contradiction. Therefore, $r_M(3,3,3)\leq 15$.

We now prove the lower bound. Let $V(K_{14})=\mathbb Z_{14}$ and let $M=\{ij:i-j\equiv 7\pmod{14}\}$. Color the remaining edges according to their differences:
\[
\begin{aligned}
D_1&=\{ij:i-j\equiv \pm1,\pm4\pmod{14}\},\\
D_2&=\{ij:i-j\equiv \pm2,\pm3\pmod{14}\},\\
D_3&=\{ij:i-j\equiv \pm5,\pm6\pmod{14}\}.
\end{aligned}
\]
Thus every edge of $K_{14}$ belongs to exactly one of $D_1,D_2,D_3,M$.

For every $i\in[3]$, the graph $D_i\cup M$ is isomorphic to $C_{14}(1,4,7)$. Indeed, multiplication by $3$ in $\mathbb Z_{14}$ maps $D_1$ to $D_2$ and preserves $M$, while multiplication by $5$ maps $D_1$ to $D_3$ and again preserves $M$. Therefore, to prove that $r_M(3,3,3)\geq 15$, it is enough to show that $C_{14}(1,4,7)$ is triangle-free.

Suppose instead that $C_{14}(1,4,7)$ contains a triangle. No two edges of the triangle can have the same cyclic distance. Indeed, if two incident edges both have distance $1$, then the third has distance $2$; if they both have distance $4$, then the third has distance $6$; and two distinct edges of distance $7$ cannot share a vertex. Thus the three edges of the triangle must have distances $1$, $4$, and $7$.

Now consider the edge of distance $7$. By translating the vertices in $\mathbb Z_{14}$, we may assume that this edge is $07$. A vertex at distance $1$ from $0$ is either $1$ or $13$, and each of these has distance $6$ from $7$. Similarly, a vertex at distance $4$ from $0$ is either $4$ or $10$, and each of these has distance $3$ from $7$. Hence no third vertex can have distances $1$ and $4$ from the two endpoints of the edge $07$. This is a contradiction. Therefore $C_{14}(1,4,7)$ is triangle-free, and consequently $r_M(3,3,3)=15$.

It remains to prove the uniqueness statement. Namely, we must show that, up to isomorphism and permutations of the colors, decomposing $K_{14}-M$ into three copies of $C_{14}(1,4)$, each of which together with the perfect matching $M$ is isomorphic to $C_{14}(1,4,7)$, is the only $3$-edge-coloring of $K_{14}-M$ that avoids monochromatic triangles.

Let $\varphi$ be a $3$-edge-coloring of $K_{14}-M$ where $M$ is a wild perfect matching, containing no monochromatic triangles. We use red, blue and green for the three colors. We have the following simple claim.

\begin{claim}\label{claim:K3K3K3-reg}
Every vertex is incident with exactly $4$ edges of each color and one wild edge. Moreover, if $uv\in M$ and $x_1,\dots,x_4$ are the four neighbors of $u$ with $\varphi(ux_i)$ being the same for all $i$, then the graph induced by $\{v,x_1,x_2,x_3,x_4\}$ is the unique monochromatic-triangle-free $2$-edge-coloring of $K_5$ in the other two colors.
\end{claim}

\begin{proofc}
If any vertex, say $u$, has $5$ incident edges of one color, say red, then together with the neighbor $v$ of $u$ in $M$, we have $6$ vertices. If any red edge appears within those $6$ vertices, we get a monochromatic triangle. If no red appears within those $6$ vertices, then, after coloring any wild edges blue or green arbitrarily, since $R(3,3)=6$, we get a monochromatic triangle. Thus every vertex is incident with at most $4$ edges of each color. Since every vertex has $12$ non-wild incident edges, every vertex is incident with exactly $4$ edges of each color.

Moreover, no edge in the graph induced by $\{v,x_1,x_2,x_3,x_4\}$ can have the same color as the edges $ux_i$ or be wild, since either would create a monochromatic triangle with $u$. Since the $2$-edge-coloring of $K_5$ avoiding monochromatic triangles is unique, the moreover statement follows directly.
\end{proofc}

Now fix a wild edge $u_1v_1$. Let
\[
X = \{x_1,x_2,x_3,x_4\}, \qquad Y = \{y_1,y_2,y_3,y_4\}, \qquad Z = \{z_1,z_2,z_3,z_4\},
\]
where the edges from $u_1$ to $X,Y,Z$ are green, blue and red respectively. By \cref{claim:K3K3K3-reg}, by relabeling, we may assume that
\begin{itemize}
    \item $x_1x_2x_3x_4v_1$ and $y_1y_4y_2v_1y_3$ are red $5$-cycles,
    \item $x_1x_4x_2v_1x_3$ and $z_1z_2z_3z_4v_1$ are blue $5$-cycles,
    \item $y_1y_2y_3y_4v_1$ and $z_1z_4z_2v_1z_3$ are green $5$-cycles.
\end{itemize}

We now consider the remaining $6$ wild edges. No wild edge can lie inside $X$, $Y$, or $Z$, since its endpoints would have the same color to $u_1$ and form a monochromatic triangle. Thus, the remaining $6$ wild edges must go between distinct pairs of $X,Y,Z$. If $m_{XY},m_{XZ}$, and $m_{YZ}$ denote the number of wild edges between the corresponding sets, then since every vertex is adjacent to exactly one edge in $M$, we have
\[
m_{XY}+m_{XZ}=4, \qquad m_{XY}+m_{YZ}=4, \qquad m_{XZ}+m_{YZ}=4,
\]
and hence $m_{XY}=m_{XZ}=m_{YZ}=2$. Thus, it is enough to understand the two wild edges between, say, $X$ and $Y$.

\begin{claim}\label{claim:K3K3K3-wild}
Given any two distinct wild edges, the four edges between their endpoints are colored with exactly two colors, each forming a perfect matching.
\end{claim}

\begin{proofc}
Suppose for contradiction that all three colors appear on the four edges between the endpoints of two distinct wild edges. Note that no two of these edges incident to the same vertex can have the same color, since otherwise we have a monochromatic triangle. Thus, the two edges of the same color form a matching. By choosing one of these wild edges to be $u_1v_1$, permuting the colors and relabeling the vertices if necessary, we may assume that the other wild edge is $x_1y_1$.

Since $x_1,x_4,y_2,y_3$ are the four red neighbors of $v_1$, by \cref{claim:K3K3K3-reg}, the graph induced by $\{u_1,x_1,x_4,y_2,y_3\}$ consists of a blue and a green $5$-cycle. Since $x_1y_1$ is wild and $y_1y_2$ is green, $x_1y_2$ must be blue. It follows that $x_1y_3$ and $x_4y_2$ are green and $x_4y_3$ is blue.

Now $x_4y_1$ cannot be blue because $x_1y_1$ is wild and $x_1x_4$ is blue. It cannot be green because $x_4y_2$ and $y_1y_2$ are green. Hence $x_4y_1$ is red. Similarly, $x_1y_4$ cannot be red through $y_1$ or green through $y_3$, so $x_1y_4$ is blue. Thus, by \cref{claim:K3K3K3-reg}, the four blue neighbors of $x_1$ are $x_3,x_4,y_2,y_4$.

Next, since $y_1,y_4,z_2,z_3$ are the four green neighbors of $v_1$, again by \cref{claim:K3K3K3-reg}, the graph induced by $\{u_1,y_1,y_4,z_2,z_3\}$ consists of a red and a blue $5$-cycle. Thus, there exists some $z\in\{z_2,z_3\}$ such that $y_1z$ is red and $y_4z$ is blue.

Since $x_1$ already has four blue neighbors and $x_1z$ cannot be red because $x_1y_1$ is wild and $y_1z$ is red, we have that $x_1z$ is green. Now $y_3z$ cannot be red through $y_1$ or green through $x_1$, so $y_3z$ is blue. Similarly, $x_4z$ cannot be red through $y_1$ or blue through $y_3$, so $x_4z$ is green.

However, since $z\in\{z_2,z_3\}$, we have that $z$ has two blue neighbors and one green neighbor in $Z$. Together with the blue edges $zy_3,zy_4$ and the green edges $zv_1,zx_1,zx_4$, we have accounted for all four blue and all four green neighbors of $z$. Thus, $zx_2$ and $zx_3$ must both be red or wild. But then $zx_2x_3$ is a red triangle since $x_2x_3$ is red, a contradiction.
\end{proofc}

Now suppose $xy\in M$ where $x\in X$ and $y\in Y$. Since $u_1x$ is green and $u_1y$ is blue, by \cref{claim:K3K3K3-wild}, $v_1x$ is blue and $v_1y$ is green. Thus, the two wild edges between $X$ and $Y$ form a perfect matching between $\{x_2,x_3\}$ and $\{y_1,y_4\}$. Similarly, the two wild edges between $Y$ and $Z$ form a perfect matching between $\{y_2,y_3\}$ and $\{z_1,z_4\}$ and the two wild edges between $X$ and $Z$ form a perfect matching between $\{x_1,x_4\}$ and $\{z_2,z_3\}$.

By reversing the orders of $X$ and $Z$ if necessary, we may assume that $x_2y_4,x_3y_1,y_2z_4,y_3z_1\in M$. It remains to determine the two wild edges between $X$ and $Z$. If $x_1z_2,x_4z_3\in M$, then by interchanging blue and green and relabeling the vertices as follows,
\[
\begin{aligned}
(x'_1,x'_2,x'_3,x'_4)&=(y_3,y_1,y_4,y_2),\\
(y'_1,y'_2,y'_3,y'_4)&=(x_2,x_4,x_1,x_3),\\
(z'_1,z'_2,z'_3,z'_4)&=(z_2,z_4,z_1,z_3),
\end{aligned}
\]
we obtain the same six monochromatic $5$-cycles described above in the new labeling and have $x'_1z'_3,x'_2y'_4,x'_3y'_1,x'_4z'_2,y'_2z'_4,y'_3z'_1\in M$. Thus, without loss of generality, we may assume
\[
M = \{u_1v_1,x_1z_3,x_2y_4,x_3y_1,x_4z_2,y_2z_4,y_3z_1\}.
\]
We now finish the proof by forcing the remaining edges to have a fixed color.

\begin{claim}
The edge $x_3y_4$ is green.
\end{claim}

\begin{proofc}
The edge $x_3y_4$ cannot be red because $x_2x_3$ is red and $x_2y_4$ is wild. Suppose for contradiction that $x_3y_4$ is blue. Then successively to avoid monochromatic triangles we have $x_1y_4$ green, $x_1y_3$ blue, $x_4y_3$ green, $x_4y_2$ blue, $x_2y_2$ green, $x_1y_2$ green, and $x_2z_4$ red. But then $x_1z_4$ has no available color, a contradiction. Thus $x_3y_4$ is green.
\end{proofc}

At this point, no further cases are required. Observe that, by \cref{claim:K3K3K3-wild}, if $aa',bb'\in M$ are distinct wild edges, then $\varphi(ab)=\varphi(a'b')$. Furthermore, the prescribed coloring and matching are preserved under simultaneously reversing the orders of $X,Y,Z$, as well as under cyclically permuting $X,Y,Z$ together with the colors green, blue and red, respectively. Thus, any forcing argument can also be applied under these symmetries.

To keep the final forcing sequence readable, we record it in six successive rounds. We repeatedly use these observations, the absence of monochromatic triangles and \cref{claim:K3K3K3-reg}. The superscript on each entry below indicates the round in which we record its color. By the above claim, $x_3y_4$ is green in round $0$.

\vspace{-.1in}
\begin{center}
\renewcommand{\arraystretch}{1.25}
\setlength{\arraycolsep}{7pt}

\resizebox{\textwidth}{!}{%
\begin{tabular}{c@{\hspace{1.5em}}c@{\hspace{1.5em}}c}
$X$--$Y$ & $X$--$Z$ & $Y$--$Z$\\[2pt]

$\begin{array}{c|cccc}
 & y_1 & y_2 & y_3 & y_4\\ \hline
x_1 &
\textcolor{green!50!black}{\mathrm{G}^{(6)}} &
\textcolor{blue}{\mathrm{B}^{(3)}} &
\textcolor{green!50!black}{\mathrm{G}^{(2)}} &
\textcolor{blue}{\mathrm{B}^{(3)}} \\
x_2 &
\textcolor{green!50!black}{\mathrm{G}^{(6)}} &
\textcolor{blue}{\mathrm{B}^{(6)}} &
\textcolor{red}{\mathrm{R}^{(6)}} &
\textcolor{violet}{\mathrm{W}} \\
x_3 &
\textcolor{violet}{\mathrm{W}} &
\textcolor{red}{\mathrm{R}^{(4)}} &
\textcolor{blue}{\mathrm{B}^{(1)}} &
\textcolor{green!50!black}{\mathrm{G}^{(0)}} \\
x_4 &
\textcolor{blue}{\mathrm{B}^{(5)}} &
\textcolor{green!50!black}{\mathrm{G}^{(4)}} &
\textcolor{blue}{\mathrm{B}^{(5)}} &
\textcolor{green!50!black}{\mathrm{G}^{(6)}}
\end{array}$

&

$\begin{array}{c|cccc}
 & z_1 & z_2 & z_3 & z_4\\ \hline
x_1 &
\textcolor{red}{\mathrm{R}^{(4)}} &
\textcolor{red}{\mathrm{R}^{(6)}} &
\textcolor{violet}{\mathrm{W}} &
\textcolor{green!50!black}{\mathrm{G}^{(6)}} \\
x_2 &
\textcolor{green!50!black}{\mathrm{G}^{(5)}} &
\textcolor{green!50!black}{\mathrm{G}^{(6)}} &
\textcolor{blue}{\mathrm{B}^{(6)}} &
\textcolor{red}{\mathrm{R}^{(6)}} \\
x_3 &
\textcolor{red}{\mathrm{R}^{(6)}} &
\textcolor{blue}{\mathrm{B}^{(4)}} &
\textcolor{green!50!black}{\mathrm{G}^{(6)}} &
\textcolor{green!50!black}{\mathrm{G}^{(5)}} \\
x_4 &
\textcolor{green!50!black}{\mathrm{G}^{(6)}} &
\textcolor{violet}{\mathrm{W}} &
\textcolor{red}{\mathrm{R}^{(6)}} &
\textcolor{red}{\mathrm{R}^{(6)}}
\end{array}$

&

$\begin{array}{c|cccc}
 & z_1 & z_2 & z_3 & z_4\\ \hline
y_1 &
\textcolor{blue}{\mathrm{B}^{(6)}} &
\textcolor{red}{\mathrm{R}^{(5)}} &
\textcolor{blue}{\mathrm{B}^{(5)}} &
\textcolor{red}{\mathrm{R}^{(6)}} \\
y_2 &
\textcolor{blue}{\mathrm{B}^{(6)}} &
\textcolor{red}{\mathrm{R}^{(6)}} &
\textcolor{green!50!black}{\mathrm{G}^{(5)}} &
\textcolor{violet}{\mathrm{W}} \\
y_3 &
\textcolor{violet}{\mathrm{W}} &
\textcolor{green!50!black}{\mathrm{G}^{(5)}} &
\textcolor{red}{\mathrm{R}^{(6)}} &
\textcolor{blue}{\mathrm{B}^{(6)}} \\
y_4 &
\textcolor{red}{\mathrm{R}^{(6)}} &
\textcolor{blue}{\mathrm{B}^{(6)}} &
\textcolor{red}{\mathrm{R}^{(4)}} &
\textcolor{blue}{\mathrm{B}^{(6)}}
\end{array}$

\end{tabular}%
}
\end{center}

Finally, it is easy to verify the above coloring has color classes isomorphic to $C_{14}(1,4)$. Indeed, place the vertices around a $14$-cycle in the order
\[
u_1,z_1,x_3,x_4,z_3,y_4,y_2,v_1,y_3,y_1,z_2,x_1,x_2,z_4.
\]
In this ordering, the red, green and blue color classes are $C_{14}(1,4)$, $C_{14}(2,3)$ and $C_{14}(5,6)$, respectively. The latter two are isomorphic to $C_{14}(1,4)$ by multiplication modulo $14$ by $3$ and $5$, respectively. This completes the uniqueness proof as desired, and completes the proof.
\end{proof}

\section{Cycles}\label{sec:cycles}

We first present a lower bound construction for $r_M(C_s,C_t)$.

\begin{theorem}\label{thm:lowerbound-cycle-vs-cycle}
For $t\geq s\geq 3$, we have
\[\CompareDisplay{cycles}{r_M(C_s,C_t)\geq t+\left\lfloor \frac{s-1}{3}\right\rfloor}.\]
\end{theorem}

\begin{proof}
Let $n=t+\left\lfloor \frac{s-1}{3}\right\rfloor-1$. We present a red-blue edge-coloring of $K_n-M$, where $M$ is a maximum matching colored wild, containing no red $C_s$ and no blue $C_t$.

Partition $V(K_n)$ into parts $A$ and $B$, where $|A|=\left\lfloor\frac{s-1}{3}\right\rfloor$, $|B|=t-1$, and at most one edge of $M$ crosses the $(A,B)$ bipartition. Now color every edge, outside of $M$, across the bipartition $(A,B)$ red and every edge, outside of $M$, within $A$ or within $B$ blue.

Since there is at most one wild edge crossing $(A,B)$ and no blue edge crosses $(A,B)$, any blue cycle must be entirely contained in $A$ or in $B$. Indeed, a cycle that meets both $A$ and $B$ must cross the bipartition at least twice. Since $s\leq t$, both $|A|<t$ and $|B|<t$. Thus, such a coloring contains no blue $C_t$.

Next, consider a red cycle $C$. Let $C_A=V(C)\cap A$ and $C_B=V(C)\cap B$. Since the only edges within $A$ or within $B$ that may be used on $C$ are edges of $M$, and $M$ is a matching, every maximal consecutive segment of vertices of $C$ lying in $B$ contains at most two vertices. Moreover, the number of such segments is at most $|C_A|$. Hence $|C_B|\leq 2|C_A|$. Thus,
\[|C|=|C_A|+|C_B|\leq 3|C_A|\leq 3|A|\leq s-1.\]
Hence such a coloring contains no red $C_s$, as desired.
\end{proof}

\begin{corollary}
For $t\geq 4$, we have
\[
\CompareDisplay{square}{r_M(C_4,C_t)=t+1}.
\]
\end{corollary}

\begin{proof}
Faudree and Schelp~\cite{FaudreeSchelp1974} proved that for $t\geq 6$, $r(C_4,C_t)=t+1$. Thus, by \cref{thm:lowerbound-cycle-vs-cycle},
\[
t+1\leq r_M(C_4,C_t)\leq r(C_4,C_t)=t+1.
\]
It remains only to verify $t=4,5$, which we include for completeness. 

For $t=4$, let $M=\{uv,xy\}$ be the wild maximum matching of $K_5$, with $w$ unmatched. To avoid a monochromatic $C_4$ on $\{u,v,x,y\}$, up to symmetry we must have $ux,uy$ red and $vx,vy$ blue. By symmetry, assume $wu$ is red. Then $wx$ and $wy$ must both be blue, since otherwise $wuyxw$ or $wuxyw$ is a red $C_4$. But then $wxvyw$ is a blue $C_4$. Hence $r_M(C_4,C_4)\leq 5$.

For $t=5$, let $R$ and $B$ be the graphs obtained by adding the three wild edges to the red and blue graphs, respectively. If $R$ contains no $C_4$, then $e(R)\leq \operatorname{ex}(6,C_4)=7$ (see \cite{Clapham1989}). Since every wild edge belongs to both $R$ and $B$, we have $e(R)+e(B)=18$, and hence $e(B)\geq 11>\operatorname{ex}(6,C_5)=9$ (see \cite{FurediGunderson2015}). Thus $B$ contains a $C_5$, so $r_M(C_4,C_5)\leq 6$.

The reverse inequalities for $t=4,5$ follow from \cref{thm:lowerbound-cycle-vs-cycle}, completing the proof.
\end{proof}

Recall that $\Compare{cycle-three}{r_M(C_3,C_3)=5}$. Interestingly, this function is not monotone increasing; we show that $\Compare{cycle-short}{r_M(C_3,C_t)=t}$ for $t\geq 4$.

\begin{theorem}\label{thm: c3-ct} For  $t\geq 4$, we have $\Compare{short}{r_M(C_3,C_t)=t}$.
\end{theorem}

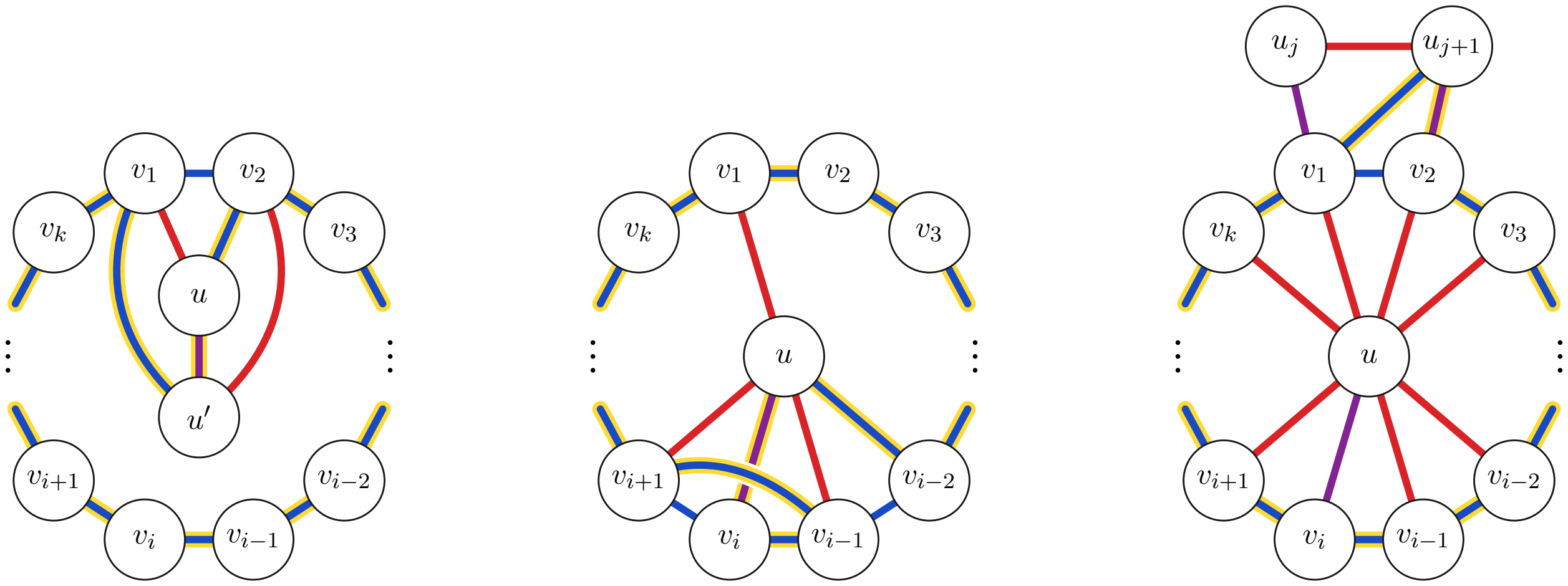
\begin{figure}[h!]
    \centering
    \resizebox{1\textwidth}{!}{\begin{tikzpicture}[
  x=1pt,y=1pt,
  vertex/.style={circle,draw=black!90,fill=white,line width=.65pt,
    minimum size=29pt,inner sep=0pt,outer sep=0pt,
    font=\fontsize{10.95}{13}\selectfont},
  edge line/.style={line width=2.65pt,line cap=round,line join=round},
  blue edge/.style={edge line,draw=cycleblue},
  red edge/.style={edge line,draw=cyclered},
  wild edge/.style={edge line,draw=cyclepurple},
  longer cycle/.style={edge line,draw=cyclegold,line width=5.8pt}
]
\definecolor{cycleblue}{HTML}{174AC4}
\definecolor{cyclered}{HTML}{D92327}
\definecolor{cyclepurple}{HTML}{832293}
\definecolor{cyclegold}{HTML}{FFDA32}

\newcommand{\cyclepositions}{%
  \foreach \name/\angle in {vk/139.5,v1/106.5,v2/73.5,v3/40.5,
                            v4/-40.5,v5/-73.5,v6/-106.5,v7/-139.5,
                            nw/164,ne/16,sw/-164,se/-16}
    \coordinate (\name) at (\angle:69pt);
}
\newcommand{\cycleedges}{%
  \draw[blue edge] (nw)--(vk)--(v1)--(v2)--(v3)--(ne)
                   (sw)--(v7)--(v6)--(v5)--(v4)--(se);
}
\newcommand{\cyclelabels}{%
  \foreach \name/\index in {vk/k,v1/1,v2/2,v3/3,v4/i-2,v5/i-1,v6/i,v7/i+1}
    \node[vertex] at (\name) {$v_{\index}$};
  \node[vertex] at (u) {$u$};
  \foreach \side in {-69,69}
    \foreach \level in {-5,0,5}
      \fill (\side,\level) circle[radius=.85pt];
}

\begin{scope}
  \cyclepositions
  \coordinate (u) at (0,22);
  \coordinate (up) at (0,-22);
  \def\leftarc{(up) .. controls (-36,6) and (-35,39) .. (v1)}
  \draw[longer cycle] (nw)--(vk)--(v1) (up)--(u)--(v2)--(v3)--(ne)
                       (sw)--(v7)--(v6)--(v5)--(v4)--(se);
  \draw[longer cycle] \leftarc;
  \cycleedges
  \draw[red edge] (u)--(v1) (up) .. controls (36,6) and (35,39) .. (v2);
  \draw[wild edge] (up)--(u);
  \draw[blue edge] \leftarc;
  \draw[blue edge] (u)--(v2);
  \cyclelabels
  \node[vertex] at (up) {$u'$};
\end{scope}

\def\panelstep{211.2124pt}
\begin{scope}[xshift=\panelstep]
  \cyclepositions
  \coordinate (u) at (0,0);
  \def\shortcut{(v7) .. controls (-34,-35) and (-8,-36) .. (v5)}
  \draw[longer cycle] (nw)--(vk)--(v1)--(v2)--(v3)--(ne)
                       (sw)--(v7) (v5)--(v6)--(u)--(v4)--(se);
  \cycleedges
  \draw[red edge] (u)--(v1) (u)--(v7) (u)--(v5);
  \draw[wild edge] (u)--(v6);
  \draw[blue edge] (u)--(v4);
  \draw[longer cycle,preaction={draw=white,line width=8pt}] \shortcut;
  \draw[blue edge] \shortcut;
  \cyclelabels
\end{scope}

\begin{scope}[xshift=2*\panelstep]
  \cyclepositions
  \coordinate (u) at (0,0);
  \coordinate (uj) at (-30,112);
  \coordinate (ujnext) at (30,112);
  \draw[longer cycle] (nw)--(vk)--(v1)--(ujnext)--(v2)--(v3)--(ne)
                       (sw)--(v7)--(v6)--(v5)--(v4)--(se);
  \cycleedges
  \foreach \name in {vk,v1,v2,v3,v4,v5,v7}
    \draw[red edge] (u)--(\name);
  \draw[wild edge] (u)--(v6) (v1)--(uj) (v2)--(ujnext);
  \draw[red edge] (uj)--(ujnext);
  \draw[blue edge] (v1)--(ujnext);
  \cyclelabels
  \node[vertex] at (uj) {$u_j$};
  \node[vertex] at (ujnext) {$u_{j+1}$};
\end{scope}
\end{tikzpicture}%
}
    \caption{An illustration of \cref{thm: c3-ct}. Wild edges are colored purple.}
    \label{fig:c3ct}
\end{figure}

\begin{proof}
It can easily be verified that that $r_M(C_3, C_4) =4$ so we assume $t\geq 5$.

Given $K_t$ with maximal matching $M$, let $\varphi$ be a red-blue coloring of $E(K_t)-M$ which is red-$K_3$-free in $K_t$. Let $C_k$ be the longest blue cycle in $K_t$. Let $v_1,...,v_k$ be the vertices of $C_k$. We will show that $k=t$ as desired. Suppose for contradiction $k\neq t$. Let $u\in V(K_t)\setminus V(C_k)$. Consider the triangle $v_1v_2u$. If $\varphi(v_1u),\varphi(v_2u)$ are both either blue or wild then we can obtain a longer cycle $v_1uv_2\cdots v_k$. Thus, without loss of generality we may assume $\varphi(uv_1)$ is red. 

First suppose $u$ is incident to an edge $uu' \in M$ and $u'\notin V(C_k)$. Then $\varphi(v_1u')$ is blue since otherwise $v_1uu'$ is a red triangle. But then $\varphi(v_2u')$ is red since otherwise $v_1u'v_2\cdots v_k$ is a longer cycle. This means, $\varphi(v_2u)$ is blue otherwise $v_2uu'$ is a red triangle. But now we can construct a longer cycle $v_1u'uv_2\cdots v_k$ (see left of \cref{fig:c3ct}).

Next suppose $uu'\in M$ and $u'\in V(C_k)$, let $u'=v_i$. Then $\varphi(uv_{i-1})$ (and $\varphi(uv_{i+1})$) is red since otherwise $v_1\cdots v_{i-1}uv_{i}\cdots v_k$ is a longer cycle (same argument holds if $\varphi(uv_{i+1})$ is blue). This implies that $\varphi(v_{i-1}v_{i+1})$ is blue otherwise $uv_{i-1}v_{i+1}$ is a red triangle. Now consider $v_{i-2}$. If $\varphi(v_{i-2}u)$ is blue, then $v_1\cdots v_{i-2}uv_iv_{i-1}v_{i+1}\cdots v_k$ is a larger cycle (see middle of \cref{fig:c3ct}). Thus $\varphi(uv_{i-2})$ is red and by a similar argument $\varphi(uv_{i+2})$ is red. We continue this argument to deduce that $\varphi(uv_j)$ is red (or wild in the case of $j=i$) for all $j\in [k]$. 

Since the edges from $u$ to $V(C_k)$ are all red, this implies $v_iv_j\notin M$ for all $i,j\in [k]$ since otherwise $v_iv_ju$ is a red triangle. Next choose two consecutive vertices of $C_k$ incident to edges in $M$ (note such vertices exist since $k\geq 3$). Let $v_j,v_{j+1}$ be such vertices where $v_ju_j,v_{j+1}u_{j+1}\in M$. If $\varphi(u_ju_{j+1})$ is blue then $v_1\cdots v_ju_ju_{j+1}v_{j+1}\cdots v_k$ is a longer blue cycle. Thus, $\varphi(u_ju_{j+1})$ is red which implies $\varphi(v_ju_{j+1})$ and $\varphi(v_{j+1}u_j)$ are blue and $v_1\cdots v_{j}u_{j+1}v_{j+1}\cdots v_k$ is a longer cycle (see right of \cref{fig:c3ct}).

Finally, we may assume that $u$ is not incident to any edge in $M$ and thus, we can assume that $k = t-1$ (since only once such $u$ can exist so if $k<t-1$ we can choose some other vertex for $u$ and $v_1$ if needed). This means there exists some $i\in [k]\setminus \{1\}$ such that $v_1v_i\in M$. Then $\varphi(uv_i)$ is blue since otherwise $v_1v_iu$ is a red triangle. Now by the same argument as the previous case, we can deduce that $\varphi(uv_j)$ is red for all $j\in [k]\setminus \{i\}$ and again this means that besides $v_1v_i$, $C_k$ cannot have any edges or chords from $M$. But this cannot be the case since $k=t-1$ and $t\geq 5$. This completes the proof.
\end{proof}

\subsection{Multicolored $C_4$}

Determining the exact value of $r(C_4;k)$ remains open for every $k\geq 5$. For general $k$, the known bounds imply \[r(C_4;k)=(1+o(1))k^2,\] so the leading quadratic term is known. However, the lower-order terms are much less understood.

For example, when $k-1$ is a prime power, the classical bounds give \[k^2-k+2\leq r(C_4;k)\leq k^2+k+1.\] Thus, even along this infinite sequence of values of $k$, the coefficient of the linear term is not determined.

In contrast, the wild matching Ramsey number can be determined through the entire linear term. Indeed, for the same infinite sequence of values of $k$, we obtain \[\CompareDisplay{square-asymptotic}{r_M(C_4;k)=k^2-k+O(1)}.\] In particular, the wild matching condition does not change the leading quadratic term, but it allows the next-order term to be determined.

\begin{theorem}\label{c4_bounds}
For $k\geq 3$,
\[\CompareDisplay{multisquare}{r_M(C_4;k)\leq k^2-k+4}.\]
Moreover, if $k-1$ is a prime power, then
\[\PUlink{multisquare}{\displaystyle k^2-k+2\leq r_M(C_4;k)\leq k^2-k+4}.\]
\end{theorem}

\begin{proof}[Proof of the lower bound in \cref{c4_bounds}]

Let $k-1$ be a prime power. To prove, the lower bound, we show that constructions showing $r(C_4;k)\geq k^2-k+2$ can be modified to also allow for a maximum matching to be colored wild. For completeness, we present the entire construction here.

Let $N = k^2-k+1$. To prove that $r_M(C_4; k) \geq k^2-k+2$, we construct a $k$-edge-coloring of $K_N-M$, where $M$ is a maximum matching colored wild, that does not contain any monochromatic $C_4$. 

First note the $N$ is odd so the size of a maximum matching in $K_N$ is $(N-1)/2$. Let $V(K_N)=\mathbb{Z}_N$ and define \[M = \left\{\{x,-x\}:x\in \left\{1,2,\dots , \frac{N-1}{2}\right\}\right\}.\] where $0$ is the vertex unmatched by $M$.

Now let $D\subset \mathbb{Z}_N$ be a \textit{perfect difference set} of size $k$, that is, a set of $k$ elements such that every nonzero element of $\mathbb{Z}_N$ can be uniquely written as $a-b$ for some $a,b\in D$. Singer proved the existence of such sets when $k-1$ is a prime power in 1938 (see \cite{Singer1938}).

For every $a\in D$, let \[S_a = \{x-a: x\in D\}.\] For any $a\in D$, clearly $0\in S_a$, and the sets  $S_a\setminus\{0\}$ partition $\mathbb{Z}_N\setminus \{0\}$. 

For any edge $xy\notin M$ (that is, $y\neq -x$ or $x+y\neq 0$), color $xy$ with the color $a$ where $a$ is the unique element of $D$ such that $x+y\in S_a$. Since $|D|=k$, this defines a $k$-edge-coloring of $K_N-M$. It remains to verify that such a coloring together with coloring $M$ wild, does not contain a monochromatic $C_4$.

Fix a color $a\in D$ and let $G_a$ denote the subgraph of $K_N$ induced on all edges colored $a$ or wild. Since the $x+(-x)=0\in S_a$, the edges of $E(G_a)$ can be defined as \[E(G_a) = \{xy: x+y\in S_a\}.\] Now suppose for a contradiction that $x_1x_2x_3x_4x_1$ is a $C_4$ in $G_a$. Then $x_1+x_2, x_2+x_3, x_3+x_4, x_1+x_4\in S_a$ which implies there exists $d_1,d_2,d_3,d_4$ such that \[x_1+x_2=d_1-a, \quad x_2+x_3 = d_2-a, \quad x_3+x_4 = d_3-a, \quad x_1+x_4 = d_4 - a.\] But then \[d_1-d_2 = x_1-x_3 = d_4-d_3 \neq 0,\] contradicting that $D$ is a perfect difference set. It follows that $r_M(C_4; k) \geq k^2-k+2$.
\end{proof}

\begin{proof}[Proof of the upper  bound in \cref{c4_bounds}] We use linear algebra to obtain an upper bound on $r_M(C_4;k)$. We begin by proving a series of claims. The first claim highlights constraints on the square of the matrix associated with a monochromatic $C_4$-free color class.

\begin{claim}\label{matrix_wild_C4}
    Let $I_A$ be an $n \times n$ anti-diagonal identity matrix with its central entry replaced by zero when $n$ is odd corresponding to a wild matching $M$. The edges of $K_n-M$ can be colored  with no monochromatic $C_4$ if and only if the adjacency matrix $A_n = \big(\sum_{i=1}^k M_i\big) + I_A$ where $M_i$ is a symmetric binary matrix such that $(M_i+I_A)^2_{jm} \le 1$ $(j \neq m)$.
\end{claim}

\begin{proofc}
    Let $(K_n)_i$ be the subgraph of $K_n$ with edges colored $i$ that are not wild and let $M_i$ be the adjacency matrix of $(K_n)_i$. To avoid a monochromatic $C_4$, we must have the number of monochromatic colored paths of length $2$ from $j$ to $m$ being at most $1$ for any pair of distinct vertices $j$ and $m$. Thus, $A_n = \big(\sum_{i=1}^k M_i\big) + I_A$ where $I_A$ is the anti-diagonal identity matrix with its central entry replaced by zero when $n$ is odd representing wild edges and $(M_i+I_A)^2_{jm} \le 1$ $(j \neq m)$.

    Conversely, given a matrix $A_n = \big(\sum_{i=1}^k M_i\big) + I_A$ and $(M_i+I_A)^2_{jm} \le 1$ $(j \neq m)$, we have a wild $k$-coloring of $K_n$ that is monochromatic $C_4$-free.
\end{proofc}

Partitioning the edges outside of the wild maximal matching $M$ into $k$ color classes gives the following lower bound for the grand sum of some matrix $M_i$.

\begin{claim}\label{M_existence}
    There is some $M_i$ with the property that $$\frac{2}{k}\Big(\frac{n(n-1)}{2} - \Big\lfloor \frac{n}{2} \Big\rfloor\Big) \leq \sum_{j,m=1}^n (M_i)_{jm}.$$
\end{claim}

The final claim determines an upper bound on the grand sum for every matrix $M_i$ given the constraints on the square of the matrix associated with a monochromatic $C_4$-free color class.

\begin{claim}\label{Chung_M_bound}
    Let $M$ be an $n \times n$ symmetric binary matrix and $A = M+I_A$ be a simple adjacency matrix with $(M+I_A)^2_{jm} \le 1$ $(j \neq m)$. Then $S = \sum_{j,m=1}^n M_{jm} \le n(\sqrt{n-3/4})+n/2-2\lfloor n/2 \rfloor$.
\end{claim}

\begin{proofc}
    From \cite{Chung}, we have $\sum_{j,m=1}^n (M +I_A)_{jm} \le n(\sqrt{n-3/4})+n/2$. Since $\sum_{j,m=1}^n (I_A)_{jm} = 2\lfloor n/2 \rfloor$, the result follows. 
\end{proofc}

We now combine these results to complete the proof of the upper bound of Theorem~\ref{c4_bounds}. From Claims~\ref{matrix_wild_C4}, \ref{M_existence}, and \ref{Chung_M_bound}, we have that $n$ must satisfy:
\[\frac{n(n-1)-2\lfloor n/2\rfloor}{k} \leq n\sqrt{n-3/4}+n/2- 2 \lfloor n/2 \rfloor.\]

We consider the parity of $n$ to show that $n \le k^2-k+3$. First, suppose that $n$ is even. Then $\lfloor n/2\rfloor=n/2$, and hence
\begin{align*}
\frac{n(n-2)}{k}
    &\leq n\sqrt{n-\frac34}-\frac n2,\\
\frac{n-2}{k}+\frac12
    &\leq \sqrt{n-\frac34}.
\end{align*}
Squaring and rearranging terms of the previous line gives
\begin{align}
\left(\frac{n-2}{k}+\frac12\right)^2-\left(n-\frac34\right)  & \leq 0 \nonumber,\\
n^2-(k^2-k+4)n+(k^2-2k+4) & \leq 0 \label{c4_final_exp}.
\end{align}
If $k^2-k+4 \leq n$, then \eqref{c4_final_exp} is strictly positive, a contradiction. Since $n$ and $k^2-k+4$ are both even, it follows that
\[
n\leq k^2-k+2.
\]

Now, suppose that $n$ is odd. Then $\lfloor n/2\rfloor=(n-1)/2$, and thus
\begin{align*}
\frac{(n-1)^2}{k}
    &\leq n\sqrt{n-\frac34}-\frac n2+1,\\
\frac{(n-1)^2}{k}+\frac n2-1
    &\leq n\sqrt{n-\frac34}.
\end{align*}
Squaring and simplifying yields
\begin{align*}
0 &\leq k^2\left[n^2\left(n-\frac34\right) -\left(\frac{(n-1)^2}{k}+\frac n2-1\right)^2 \right]\\
&=(n-1)\left[-n^3+(k^2-k+3)n^2+3(k-1)n+(k-1)^2\right].
\end{align*}
Since $n>1$, we obtain
\[0 \leq -n^3+(k^2-k+3)n^2+3(k-1)n+(k-1)^2.\]

Set $A=k^2-k+3$. If $n>A$, then $n$ and $A$ are both odd, so $n\geq A+2$. Consequently,
\begin{align*}
-n^3+An^2+3(k-1)n+(k-1)^2
&=n^2(A-n)+3(k-1)n+(k-1)^2\\
&\leq -2n^2+3(k-1)n+(k-1)^2\\
&<0,
\end{align*}
where the final inequality follows from $n\geq k^2-k+5>2(k-1)$. This is a contradiction, and therefore
\[
n\leq k^2-k+3.
\]
Thus, in either case, we have $r_M(C_4;k)=n+1\leq k^2-k+4.$
\end{proof}

\section{Stars}\label{sec:stars}
Let $S_k$ denote the star with $k$ leaves, $S_k = K_{1,k}$. 

\begin{theorem} 
For integers $k \ge 1$ and $t_1, t_2, \dots, t_k \ge 2$, we have
\[
\CompareDisplay{stars}{r_M(S_{t_1}, S_{t_2}, \dots, S_{t_k}) = \sum_{i=1}^{k} (t_i - 2) + 3}.
\]
\end{theorem}

\begin{proof}
Let $N = \sum_{i=1}^{k} (t_i - 2) + 3$ and $n = N - 1 = \sum_{i=1}^{k} (t_i - 2) + 2$.

We first prove the upper bound. Let $K_N$ be the complete graph of order $N$ with wild maximal matching $M$ of size $\lfloor N/2\rfloor$. Let $v$ be any vertex incident to a wild edge $uv \in M$. 
The set of remaining vertices $X = V(K_N) \setminus \{u, v\}$ has size
\[
|X| = N - 2 = \sum_{i=1}^{k} (t_i - 2) + 1.
\]
Consider any $k$-edge-coloring of $E(K_N - M)$. Look at the $N-2$ edges incident between $u$ and $X$. By the Pigeonhole Principle, if no color $i$ appears at least $t_i - 1$ times, the maximum total number of edges between $u$ and $X$ would be bounded by
\[
\sum_{i=1}^{k} (t_i - 2) = N - 3.
\]
Since $|X| = N - 2$, there must exist some color $\alpha \in [k]$ such that $u$ is incident to at least $t_\alpha - 1$ edges of color $\alpha$ in $X$. Together with the wild edge $uv \in M$, vertex $u$ acts as the center for a monochromatic star $S_{t_\alpha}$ in color $\alpha$. Thus, a  monochromatic star is always formed. This proves our upper bound.

For the lower bound, we prove $r_M(S_{t_1}, \dots, S_{t_k}) > N - 1$.

To establish the lower bound, we construct a $k$-edge-coloring of $E(K_n - M)$ that avoids a monochromatic star $S_{t_i}$ in color $i$ for every $i \in [k]$. We say a vertex $x$ is saturated by a matching $M$ if $x$ is an endpoint of an edge in $M$. 

Let $K_n$ be an edge-colored complete graph with wild maximal matching $M$, where $E(K_n - M)$ is colored with colors from $[k]$. A vertex $x \in V(K_n)$ is the center of a monochromatic star $S_{t_i}$ in color $i$ if and only if its regular degree in color $i$, denoted $d_i(x)$, satisfies
\[
d_i(x) + \mathbf{1}_{\{x \text{ is saturated by } M\}} \ge t_i.
\]
Equivalently, the coloring avoids all monochromatic stars $S_{t_i}$ across all $i \in [k]$ if and only if for every $x \in V(K_n)$ and every $i \in [k]$:
\[
d_i(x) \le 
\begin{cases}
t_i - 2, & \text{if } x \text{ is saturated by } M, \\
t_i - 1, & \text{if } x \text{ is unsaturated by } M.
\end{cases}
\]

We divide the construction into two cases based on the parity of $n$.

\textbf{Case 1: $n$ is even.} Note that every $K_{2m}$ can be partitioned into $2m-1$ edge disjoint perfect matchings. Because $n$ is even, by the above fact, $K_n$ decomposes into $n - 1$ edge-disjoint perfect matchings:
\[
E(K_n) = M_0 \cup M_1 \cup M_2 \cup \dots \cup M_{n-2}.
\]
Let $M_0$ be the the wild maximal matching. Note that vertex $x \in V(K_n)$ is saturated by $M_0$. The remaining edges in $E(K_n - M_0)$ consists of exactly
\[
(n - 1) - 1 = n - 2 = \sum_{i=1}^{k} (t_i - 2)
\]
edge-disjoint perfect matchings $\{M_1, M_2, \dots, M_{n-2}\}$. Partition this collection into $k$ disjoint subsets $\mathcal{M}_1, \dots, \mathcal{M}_k$ such that $|\mathcal{M}_i| = t_i - 2$ for each $i \in [k]$. For each color $i$, define the edge set to be
\[
E_i = \bigcup_{M \in \mathcal{M}_i} M.
\]
Since each matching $M \in \mathcal{M}_i$ is a spanning perfect matching, every vertex $w \in V(K_n)$ has non-wild degree
\[
d_i(w) = |\mathcal{M}_i| = t_i - 2.
\]
Because each vertex is incident to exactly $1$ wild edge from $M$, the maximum monochromatic star in color $i$ centered at any vertex has size $(t_i - 2) + 1 = t_i - 1 < t_i$. Thus, no monochromatic $S_{t_i}$ is formed.

\textbf{Case 2: $n$ is odd.} Since $n$ is odd, any maximum matching of $K_n$ has size $\frac{n-1}{2}$, saturating $n - 1$ vertices and leaving exactly one unsaturated vertex, say $v$. Let $V' = V(K_n) \setminus \{v\}$.

By Walecki's Theorem \cite{a-08}, $K_n$ decomposes into $\frac{n-1}{2}$ edge-disjoint Hamiltonian cycles:
\[
E(K_n) = C_1 \cup C_2 \cup \dots \cup C_{\frac{n-1}{2}}.
\]
Consider the cycle $C_1$. Let $x, y \in V'$ denote the two neighbors of $v$ on $C_1$. Removing $v$ and its two incident edges $\{vx, vy\}$ from $C_1$ leaves a Hamiltonian path $P = C_1 - v$ on $V'$. Since $|V'| = n - 1$ is even, $P$ has an odd length of $n - 2$ edges. 

Alternating along the edges of the path $P$ decomposes $E(P)$ into two disjoint matchings on $V'$:
\begin{enumerate}
    \item A perfect matching $M$ of $V'$ of size $\frac{n-1}{2}$.
    \item A matching $M'$ of size $\frac{n-3}{2}$ on $V'$ saturating all vertices of $V' \setminus \{x, y\}$.
\end{enumerate}
By relabeling vertices if necessary, we take $M$ to be the wild maximum matching of $K_n$.

The remaining edges of $C_1$ in $K_n - M$ form the subgraph
\[
H_1 = C_1 - M = M' \cup \{vx, vy\}.
\]
We determine the degree of each vertex in $H_1$. The vertex $v$ is incident to $\{vx, vy\}$, so $d_{H_1}(v) = 2$. The endpoints $x$ and $y$ are unsaturated by $M'$ and each incident to one edge to $v$, thus $d_{H_1}(x) = 1$ and $d_{H_1}(y) = 1$. Every vertex $w \in V' \setminus \{x, y\}$ is saturated by $M'$ and not incident to $v$ in $H_1$, thus $d_{H_1}(w) = 1$.

Thus, $d_{H_1}(v) = 2$ and $d_{H_1}(w) = 1$ for all $w \in V'$.

The remaining edge set $E(K_n - M)$ decomposes into
\[
E(K_n - M) = H_1 \cup C_2 \cup C_3 \cup \dots \cup C_{\frac{n-1}{2}},
\]
consisting of $H_1$ and $\frac{n-3}{2}$ edge-disjoint Hamiltonian cycles, each of which is $2$-regular on all $n$ vertices.

Because $n$ is odd, $n - 2 = \sum_{i=1}^k (t_i - 2)$ is odd. Therefore, at least one $t_j - 2$ must be odd. Without loss of generality, let $t_1 - 2$ be odd, so that $t_1 - 2 \ge 1$ and $t_1 - 3$ is even.

We color $H_1$ with color $1$, and set
\[
a_1 = t_1 - 3, \qquad a_i = t_i - 2 \quad (i \ge 2), \qquad J = \{i \in [k] : a_i \text{ is odd}\}.
\]
Since $a_1$ is even and $\sum_{i=1}^k a_i = n - 3$ is even, we have $1 \notin J$ and $|J|$ is even. From the remaining $\frac{n-3}{2}$ Hamiltonian cycles $\{C_2, \dots, C_{\frac{n-1}{2}}\}$, we assign each color $i \in [k]$ exactly $\lfloor a_i / 2 \rfloor$ complete cycles. The number of unassigned Hamiltonian cycles remaining is
\[
\frac{n-3}{2} - \sum_{i=1}^k \left\lfloor \frac{a_i}{2} \right\rfloor = \frac{|J|}{2}.
\]

Next, partition the indices in $J$ arbitrarily into $\frac{|J|}{2}$ ordered pairs. For each pair $(i, j)$, take one of the remaining Hamiltonian cycles and, starting at the unsaturated vertex $v$, color its edges alternately $i, j, i, j, \dots$ along the cycle. Because the cycle has odd length $n$, its first and last edges (both incident to $v$) receive color $i$. Consequently, this cycle contributes one edge of color $i$ and one edge of color $j$ to every saturated vertex $w \in V'$, while contributing two edges of color $i$ and zero edges of color $j$ to $v$.

We now check the non-wild degree $d_i(u)$ of every vertex $u \in V(K_n)$ in each color $i \in [k]$.
First, for any saturated vertex $w \in V'$, we have $d_1(w) = d_{H_1}(w) + 2\lfloor a_1/2 \rfloor = 1 + (t_1 - 3) = t_1 - 2$. For each $i \ge 2$ with $i \notin J$, $d_i(w) = 2(a_i/2) = t_i - 2$, and for each $i \in J$, $d_i(w) = 2\lfloor a_i/2 \rfloor + 1 = a_i = t_i - 2$. Since $w$ is incident to exactly one wild edge from $M$, the maximum monochromatic star centered at $w$ in any color $i \in [k]$ has size $(t_i - 2) + 1 = t_i - 1 < t_i$.
Next, for the unsaturated vertex $v$, we have $d_1(v) = d_{H_1}(v) + 2\lfloor a_1/2 \rfloor = 2 + (t_1 - 3) = t_1 - 1$. For each unpaired color $i \notin J \cup \{1\}$, we have $d_i(v) = a_i = t_i - 2$. For each ordered pair $(i, j)$ in $J$, we have
    \[
    d_i(v) = 2\left\lfloor \frac{a_i}{2} \right\rfloor + 2 = a_i + 1 = t_i - 1
    \quad \text{and} \quad
    d_j(v) = 2\left\lfloor \frac{a_j}{2} \right\rfloor = a_j - 1 = t_j - 3.
    \]
    Since $v$ has no incident wild edge, the maximum monochromatic star centered at $v$ in any color $i \in [k]$ has size $d_i(v) \le t_i - 1 < t_i$.

Thus, no monochromatic star $S_{t_i}$ exists in any color $i \in [k]$, and so $r_M(S_{t_1}, \dots, S_{t_k}) > n$.
\end{proof}

\section{Triangles versus matching immune graphs}\label{sec:immune}

In 1972, Chv\'atal and Harary \cite{CH} proved the following lemma.

\begin{lemma}[Chv\'atal--Harary \cite{CH}]
Let $G$ be a connected $n$-vertex graph and $H$ be a graph with $\chi(H)=t$. Then $r(G,H)\geq (t-1)(n-1)+1$.
\end{lemma}

In particular, this implies $r(K_t,G)\geq (t-1)(n-1)+1$ for each connected $n$-vertex graph $G$. As it turns out, there are some graphs $G$ and values of $t$ for which this is the correct Ramsey number, including the case where $t=3$ and $G$ is the so-called \emph{wheel} $W_n=K_1+C_{n-1}$ or the \emph{book} $B_n = K_1 + K_{1,n}$. 

\begin{theorem}[Burr--Erd\H{o}s \cite{BurrErdos1983}]\label{thm:Burr-Erdos} For $n\geq 6$, we have $r(K_3, W_n)=2n-1$ .
\end{theorem}

\begin{theorem}[Rousseau--Sheehan \cite{RousseauSheehan1978}]\label{thm:RousseauSheehan}For $n\geq 2$, we have $r(K_3, B_n)=2n+3$ .
\end{theorem}

When $M$ is a wild maximum matching, we obtain an analogue of the lemma of Chv\'atal and Harary for the case $H=K_t$. Recall, a graph $G$ is \emph{matching immune} if it has no matching cut, that is, $G-S$ is connected for any matching $S$ in $G$.

\begin{lemma}\label{lem:lower-immune}
    Let $n \ge 3$ and $t \ge 3$. Let $G$ be an $n$-vertex matching immune graph. Then $\Compare{immune}{r_M(K_t, G)\geq (t-1)(n-1)+1}$.
\end{lemma}

\begin{proof}
Let $G$ be an $n$-vertex matching immune graph and let $N=(t-1)(n-1)$. We construct a red-blue coloring of $K_{N}-M$, where $M$ is a wild maximum matching, that is red $K_t$-free and blue $G$-free. Partition the vertices of $K_N$ into $t-1$ sets, each of size $n-1$. Color all edges within these sets blue, and let $M$ be a maximum matching between the sets. Such a matching, of size $\lfloor N/2\rfloor$, can be easily constructed greedily by pairing up vertices from the two largest remaining parts. The remaining edges are colored red. Thus, the blue subgraph consists of $(t-1)$ disjoint copies of $K_{n-1}$ with a maximum matching between all vertices, and the red subgraph consists of a Tur\'{a}n graph $T_{t-1}(N)$. It follows that this coloring is red $K_t$-free. It remains to show that the blue subgraph is $G$-free. 

Suppose, for contradiction, that the blue subgraph contains a copy of $G$. Since the blue subgraph is $(t-1)$ disjoint copies of $K_{n-1}$ with a maximum matching between all vertices, any copy of the $n$-vertex graph $G$ must lie within at least two parts of the blue subgraph and contain at least one edge of $M$. Consider a matching of $G$ that contains these edges of $M$. Removing this matching would then result in $G$ being disconnected, contradicting $G$ being matching immune.
\end{proof}

It can easily be verified that wheels are matching immune, thus \cref{lem:lower-immune} gives the correct wild-matching Ramsey number in the case where $t=3$ and $G$ is the wheel. 

\begin{corollary} For $n \ge 6$, we have
$\Compare{wildwheel}{r_M(K_3,W_n)=r(K_3,W_n)=2n-1}$.    
\end{corollary}

\begin{proof}
Since $W_n$ is a matching immune graph on $n$ vertices, \cref{lem:lower-immune} with $t=3$ gives $2n-1\leq r_M(K_3,W_n)\leq r(K_3,W_n)$. By \cref{thm:Burr-Erdos}, we have $r(K_3,W_n)= 2n-1$ so $r_M(K_3,W_n)=2n-1$.
\end{proof}

Another easily verified family of matching immune graphs is complete bipartite graphs $K_{2,n}$ for $n \ge 3$. 

\begin{corollary}
    For $n\ge 3$, we have $\Compare{bipartite}{r_M(K_3,K_{2,n})=r(K_3,K_{2,n})=2n+3}$.
\end{corollary}

\begin{proof}
Since $K_{2,n}$ is a matching immune graph on $n+2$ vertices for $n \ge 3$, \cref{lem:lower-immune} with $t=3$ gives $2(n+1)+1 = 2n+3 \leq r_M(K_3,K_{2,n})\leq r(K_3,K_{2,n})$. By \cref{thm:RousseauSheehan}, since $K_{2,n}\subseteq B_n$, we have $r(K_3,K_{2,n}) \leq r(K_3, B_n)=2n+3$. It follows that $r_M(K_3,K_{2,n})=r(K_3,K_{2,n})=2n+3$.
\end{proof}

\section{Conclusion}
In this paper, we initiated a study of wild-matching Ramsey numbers for various families of graphs. We were able to determine families of graphs for which a wild maximum matching decreases the classical Ramsey number, \cref{tab:comres}. Most notably, we proved that for all graphs exhibiting polynomial classical Ramsey growth, the wild-matching Ramsey number shares the same asymptotic growth rate. Furthermore, we established exact values and tight bounds for several specific graph families, including cliques, paths, stars, cycles, and wheels. We determined exact values for specific small cliques, showing that $\Compare{end-four}{r_M(K_4, K_4) = 15}$ and $\Compare{end-triangle}{r_M(3, 3, 3) = 15}$. We also provided a general formula for the wild-matching Ramsey number of any sequence of stars. In the table below we compare the wild-matching Ramsey number to the classical result. 

\begin{table}
    \centering
    \renewcommand{\arraystretch}{1.6}
    \begin{tabular}{p{0.48\textwidth} p{0.48\textwidth}}
        \toprule
        \textbf{Wild-Matching Ramsey ($r_M$)} & \textbf{Classical Ramsey ($r$)} \\
        \midrule
        $r_{M}(P_{3};k)=3$, $r_{M}(P_{4};k)=4$ & $r(P_{3};k)=k+O(1)$, $r(P_{4};k)=2k+O(1)$ \\
        $r_{M}(G;k)=k^{\alpha+o(1)}$ \newline (for connected $G\not\subseteq P_{4}$ with polynomial growth) & $r(G;k)=k^{\alpha+o(1)}$ \\
        $r_{M}(3,3)=5$ & $r(3,3)=6$ \\
        $r_{M}(3,4)=8$ & $r(3,4)=9$ \\
        $r_{M}(4,5)=25$ & $r(4,5)=25$ \\
        $r_{M}(4,4)=15$ & $r(4,4)=18$ \\
        $r_{M}(3,3,3)=15$ & $r(3,3,3)=17$ \\
        $r_{M}(C_{s},C_{t})\ge t+\lfloor\frac{s-1}{3}\rfloor$ $(t\ge s\ge3)$ & 
        $r(C_{s},C_{t}) = 
        \begin{cases} 
        2t - 1 & \text{for odd } s \\ 
        t + \frac{s}{2} - 1 & \text{for even } s,t \\ 
        \max \{t + \frac{s}{2} - 1,2s - 1\} & \text{for even } s \text{, odd } t
        \end{cases}$ \newline (for $t\ge s\ge3,$ $(s,t)\ne (3,3),(4,4)$) \\
        $r_{M}(C_{4},C_{t})=t+1$ $(t\ge4)$ & $r(C_{4},C_{t})=t+1$ \newline $(t\ge6$; $r(C_{4},C_{4})=6,$ $r(C_{4},C_{5})=7)$ \\
        $r_{M}(C_{3},C_{t})=t$ $(t\ge4)$ & $r(C_{3},C_{t})=2t-1$ $(t\ge4)$ \\
        $k^{2}-k+2\le r_{M}(C_{4};k)\le k^{2}-k+4$ \newline ($k-1$ a prime power) & $k^{2}-k+2\le r(C_{4};k)\le k^{2}+k+1$ \newline ($k-1$ a prime power) \\
        $r_{M}(S_{t_{1}},\dots,S_{t_{k}})=\sum_{i=1}^{k}(t_{i}-2)+3$ & $r(S_{t_{1}},\dots,S_{t_{k}})=\sum_{i=1}^{k}(t_{i}-1)+\epsilon$ \newline $(\epsilon\in\{1,2\})$ \\
        $r_{M}(K_{t},G)\ge(t-1)(n-1)+1$ \newline ($G$ matching immune on $n$ vertices) & $r(K_{t},G)\ge(t-1)(n-1)+1$ \newline (for any connected $n$-vertex $G$; $n \ge 3$, $t \ge 3$) \\
        \bottomrule
    \end{tabular}
    \caption{Comparison of wild-matching Ramsey numbers ($r_M$) and classical Ramsey numbers ($r$) across graph families.}
    \label{tab:comres}
\end{table}

\newpage
\nocite{BR73,Clap87,GG55,Irving74,LMS21,LW00,LiLin25,Sun07}
\bibliographystyle{abbrv}
\bibliography{references,pop-ups/comparisons}

\end{document}